\documentclass[11pt]{amsart}
\usepackage[T1]{fontenc}
\usepackage{lmodern}
\usepackage{microtype}
\usepackage{xcolor}
\usepackage{amsmath,amssymb,mathtools}
\usepackage{enumitem}
\usepackage[margin=1.12in]{geometry}
\usepackage[colorlinks=true,linkcolor=blue!50!black,citecolor=blue!50!black,urlcolor=blue!50!black]{hyperref}
\hypersetup{pdftitle={Positive gradings of local algebras and solvability of new Yau algebras},pdfsubject={Research manuscript},pdfkeywords={new Yau algebra; socle; derivations; quasihomogeneity}}

\newtheorem{theorem}{Theorem}[section]
\newtheorem{proposition}[theorem]{Proposition}
\newtheorem{lemma}[theorem]{Lemma}
\newtheorem{corollary}[theorem]{Corollary}
\newtheorem{maintheorem}{Main Theorem}

\theoremstyle{definition}

\newtheorem{example}[theorem]{Example}
\theoremstyle{remark}
\newtheorem{remark}[theorem]{Remark}
\newcommand{\C}{\mathbb C}
\newcommand{\Z}{\mathbb Z}
\newcommand{\m}{\mathfrak m}
\newcommand{\n}{\mathfrak n}
\newcommand{\OO}{\mathcal O}
\newcommand{\Der}{\operatorname{Der}_{\C}}
\newcommand{\Soc}{\operatorname{Soc}}
\newcommand{\Ann}{\operatorname{Ann}}
\newcommand{\ad}{\operatorname{ad}}

\newcommand{\coker}{\operatorname{coker}}
\newcommand{\Hess}{\operatorname{Hess}}
\newcommand{\adj}{\operatorname{adj}}
\newcommand{\Spec}{\operatorname{Spec}}
\newcommand{\End}{\operatorname{End}_{\C}}
\newcommand{\Hom}{\operatorname{Hom}_{\C}}
\newcommand{\gl}{\mathfrak{gl}}
\newcommand{\slie}{\mathfrak{sl}}
\newcommand{\wt}{\operatorname{wt}}
\newcommand{\mult}{\operatorname{mult}}
\newcommand{\Hilb}{\operatorname{Hilb}}

\newcommand{\sh}[1]{\langle #1\rangle}
\setlist[enumerate]{label=\textup{(\roman*)},leftmargin=2.4em}

\title[Positive gradings and new Yau algebras]{Positive gradings of local algebras and solvability of new Yau algebras}
\author{Zhiwen Liu}
\address{Beijing Institute of Mathematical Sciences and Applications, Beijing 100084, China}
\email{liuzhiwen@bimsa.cn}

\author{Stephen S.-T. Yau}
\thanks{Yau is supported by the Tsinghua University Education Foundation.}

\address{Department of Mathematical Sciences, Tsinghua University, Beijing 100084, China}
\email{yau@uic.edu}

\author{Hao Zuo}
\address{Beijing Institute of Mathematical Sciences and Applications, Beijing 100084, China}
\email{zuohao@bimsa.cn}

\date{October 21, 2026}

\begin{document}
\begin{abstract}
We give a criterion for a finite-dimensional local commutative complex algebra to admit a positive integer grading with no negative derivations. It uses the adjoint spectrum of a derivation and its action by multiplication outside the socle. For new moduli algebras of isolated hypersurface singularities, we prove that the derivation Lie algebra is solvable exactly when the singularity is not stably of type $D_4$. We also classify positive gradings without negative derivations on extensions by socle directions and compute the resulting semisimple quotient. Applied to $A(f)\ltimes\C^r$, where $A(f)$ is a Tjurina algebra and $f$ has multiplicity at least four, this determines the existence of positive gradings and preserves the analytic classification of $f$. An explicit family has constant semisimple quotient $\slie_r(\C)$ but admits a positive grading at only one parameter value. Finally, the absence of negative derivations for every weighted homogeneous new moduli algebra has also been given.
\end{abstract}
\maketitle

\section{Introduction}

Let $f\in\m^2\subset\OO_n=\C\{x_1,\ldots,x_n\}$ define an isolated hypersurface singularity at the origin. Two hypersurface germs are analytically equivalent when their equations satisfy $g=u(f\circ\Phi)$, where $u$ is a unit and $\Phi$ is an analytic change of coordinates. A germ is quasihomogeneous if it is analytically equivalent to a weighted homogeneous polynomial with positive weights.

Write
\[
 J_f=(f_1,\ldots,f_n),\qquad f_i=\frac{\partial f}{\partial x_i},
 \qquad h_f=\det\Hess(f).
\]
The Tjurina algebra and the new moduli algebra are
\[
 A(f)=\OO_n/(f,J_f),\qquad A^*(f)=\OO_n/(f,J_f,h_f).
\]
The first quotient comes from deformation theory. A first-order deformation has equation $f+\varepsilon g$, where $\varepsilon^2=0$. The changes $x_i\mapsto x_i+\varepsilon a_i$ and multiplication by $1+\varepsilon b$ replace $g$ by
\[
 g+\sum_i a_i f_i+bf.
\]
Thus the first-order deformation classes form the underlying vector space of $A(f)$; see \cite[Chapter~II, Corollary~1.17]{GLS2007}. Its multiplication carries further information. For fixed ambient dimension, the Mather--Yau theorem says that the isomorphism class of $A(f)$ determines the analytic type of the hypersurface germ \cite{MY1982}.

We study the derivation Lie algebras
\[
 L(f)=\Der(A(f)),\qquad L^*(f)=\Der(A^*(f)),
\]
called the Yau algebra and the new Yau algebra. Their geometric meaning can be read from the Leibniz rule. Let $R$ be a finite-dimensional commutative $\C$-algebra. A $\C$-linear map $D:R\to R$ is a derivation exactly when $\mathrm{id}+\varepsilon D$ defines an automorphism of $R[\varepsilon]/(\varepsilon^2)$ over $\C[\varepsilon]/(\varepsilon^2)$. Hence $\Der(R)$ describes the infinitesimal automorphisms of the finite scheme $\Spec R$. The new Yau algebra describes these automorphisms after imposing the Hessian relation; see \cite{CHYZ2020}.

Positive weights also have a geometric meaning. If $f$ has weights $w_1,\ldots,w_n$ and degree $d$, then
\[
 f(\lambda^{w_1}x_1,\ldots,\lambda^{w_n}x_n)=\lambda^d f(x).
\]
This scaling preserves the hypersurface and contracts it to the origin as $\lambda\to0$. Its infinitesimal generator is the Euler derivation $E=\sum_i w_i x_i\partial_{x_i}$. A homogeneous derivation $D$ has degree $q$ precisely when $[E,D]=qD$. Negative derivations therefore lower the weights defined by this scaling.

For weighted homogeneous $f$, Euler's identity identifies $A(f)$ with the Jacobian algebra $M(f)=\OO_n/J_f$. This is the coordinate ring of the critical scheme defined by $f_1=\cdots=f_n=0$. The Jacobian matrix of these equations is $\Hess(f)$. Its determinant defines the singular subscheme of this zero-dimensional complete intersection; see \cite[Remark~1.2]{MYZ2020}. The Hessian determinant also generates the socle of $M(f)$ by the theorem of Scheja--Storch \cite{SS1975}. Consequently,
\begin{equation}\label{eq:intro-quotient}
 A^*(f)=M(f)/\Soc(M(f)).
\end{equation}

The binary cubic $f=x^3+y^3$ shows how this quotient changes derivations. Here
\[
 M(f)=\C[x,y]/(x^2,y^2),\qquad
 A^*(f)=\C[x,y]/(x^2,xy,y^2).
\]
The derivations $xy\partial_x$ and $xy\partial_y$ of $M(f)$ become zero in the quotient. In the other direction, $y\partial_x$ and $x\partial_y$ define derivations of $A^*(f)$ but do not lift to $M(f)$. For instance, any lift of $y\partial_x$ would satisfy $D(x)=y+cxy$ for some $c\in\C$. It would then give $D(x^2)=2xy\ne0$ in $M(f)$. This is the binary cubic case of the calculations in \cite[Proposition~7.2]{CHYZ2020}. Since the maximal ideal of $A^*(f)$ has square zero, every linear endomorphism of that ideal is a derivation. Thus $L^*(f)\cong\gl_2(\C)$. The comparison problem is to determine the degrees of these lost and additional derivations and their effect on the Lie algebra.

We first consider the grading problem for an arbitrary nonzero finite-dimensional local commutative $\C$-algebra $B$. Let $\n$ be its maximal ideal and put $S_1=\Soc(B)\cap\n$ and $\mathfrak g=\Der(B)$. For $E\in\mathfrak g$, define
\begin{equation}\label{eq:intro-TE}
 T_E:\n\longrightarrow\mathfrak g,\qquad T_E(a)=[E,aE]=E(a)E.
\end{equation}
Xu--Yau \cite{XY1996} and Ma--Yau--Zhu--Zuo \cite{MYZZ2024} used adjoint spectra and multiplication by derivations to recognize quasihomogeneity under additional hypotheses. A socle element annihilates every derivation, so multiplication cannot detect a cotangent direction represented by such an element. Our criterion tests the other directions and recovers the socle weights from maps into the socle. It applies to arbitrary local algebras and does not require the derivation Lie algebra to be centerless.

\begin{maintheorem}\label{thm:local-criterion}
For a nonzero finite-dimensional local commutative $\C$-algebra $B$, the following conditions are equivalent.
\begin{enumerate}
\item There exists a grading
\[
 B=\C\oplus\bigoplus_{r>0}B_r
\]
by positive integers for which $\Der(B)_q=0$ whenever $q<0$.
\item There exists $E\in\Der(B)$ such that $\ad E$ is semisimple with spectrum in $\Z_{\geq0}$ and
\begin{equation}\label{eq:kernel-condition}
 \ker(T_E:\n\to\mathfrak g)\subseteq\n^2+S_1.
\end{equation}
\end{enumerate}
If $\n^2\ne0$ and \textup{(ii)} holds, the semisimple part $E_s$ itself defines a grading as in \textup{(i)}.
\end{maintheorem}

The proof constructs the grading from the semisimple part of $E$ when $\n^2\ne0$. When $\n^2=0$, all generators may be assigned degree one. The criterion uses both $\Der(B)$ and its natural $B$-module structure.

Our second result gives the complete solvability classification for new Yau algebras. Chen--Hussain--Yau--Zuo \cite{CHYZ2020} proved solvability in the weighted homogeneous case of multiplicity at least four and computed the nonsolvable binary cubic example. We include multiplicity three, nonquasihomogeneous germs, and quadratic suspensions. The proof combines a statement about socle quotients of local complete intersections with Schulze's criterion \cite{Schulze2010}, Perepechko's extremal classification \cite{Perepechko2014}, and Yau's solvability theorem \cite{Yau1991}.

\begin{maintheorem}\label{thm:main-solvable}
Let $f\in\m^2\subset\OO_n$ define an isolated hypersurface singularity. The new Yau algebra $L^*(f)$ is solvable unless $f$ is stably analytically equivalent to a singularity of type $D_4$. In that exceptional case,
\[
 L^*(f)\cong\gl_2(\C),
\]
and its Levi factor is $\slie_2(\C)$.
\end{maintheorem}

Stable analytic equivalence allows addition or removal of nondegenerate quadratic variables. The zero algebra, which occurs for a Morse singularity, is assigned the zero derivation Lie algebra.

The general grading criterion also applies beyond new moduli algebras. Geometrically, one can add independent tangent directions to a finite scheme and require their products with the maximal ideal to vanish. Algebraically, this is a trivial extension by copies of the residue field. We determine all positive gradings without negative derivations on these extensions, up to algebra automorphisms, and compute their semisimple quotients.

\begin{maintheorem}\label{thm:main-socle}
Let $R\ne\C$ be a finite-dimensional local commutative algebra with maximal ideal $\m$ and $S=\Soc(R)\subseteq\m^2$. Put $T=\m/\m^2$. For $r\geq1$, let $V=\C^r$ and form
\[
 B=R\ltimes V,\qquad (a,v)(b,w)=(ab,\bar a w+\bar b v),
\]
where bars denote residues in $R/\m=\C$.
\begin{enumerate}
\item Every connected positive integer grading of $B$ is carried by an algebra automorphism to one preserving $R$ and $V$. Such a grading has no negative derivations if and only if $\Der(R)$ has no negative part, $V$ is concentrated in one degree $c$, and
\[
 \max\{a:T_a\ne0\}\leq c\leq\min\{b:S_b\ne0\}.
\]
If $\Der(R)$ has no negative part, this interval is nonempty. Thus $B$ satisfies the equivalent conditions of Main Theorem~\ref{thm:local-criterion} if and only if $R$ does.
\item The semisimple quotients satisfy
\[
 \frac{\Der(B)}{\operatorname{rad}\Der(B)}
 \cong \frac{\Der(R)}{\operatorname{rad}\Der(R)}\oplus\slie_r(\C),
\]
where $\operatorname{rad}$ denotes the solvable radical and $\slie_1(\C)=0$.
\end{enumerate}
\end{maintheorem}

The four-block description of derivations of a trivial extension is known \cite{MMV2017}. We use it to obtain the weight interval and the semisimple quotient in Main Theorem~\ref{thm:main-socle}. Lemma~\ref{lem:socle-splitting} shows that every finite local algebra admits a decomposition of this form after separating its socle directions in the cotangent space. The remaining algebra is unique up to isomorphism.

For an isolated hypersurface germ $f\in\m^4$, we apply this decomposition to
\[
 B_r(f)=A(f)\ltimes\C^r.
\]
Theorem~\ref{thm:Tjurina-extensions} proves that $B_r(f)$ admits a positive grading if and only if $f$ is quasihomogeneous. In that case it admits one without negative derivations. Its semisimple quotient is always $\slie_r(\C)$, and its isomorphism class determines $r$ and the analytic type of $f$. For $r\geq3$, these algebras cannot be new moduli algebras of isolated hypersurface singularities, by Main Theorem~\ref{thm:main-solvable}. Thus this application concerns a class outside the earlier characterization of new moduli algebras.

The family $f_t=x^5+y^5+t x^3y^3$ makes the distinction explicit. Proposition~\ref{prop:parameter-family} proves directly that $B_r(f_t)$ admits a positive grading exactly when $t=0$, although its semisimple quotient is $\slie_r(\C)$ for every $t$. For $t\ne0$, every derivation of $A(f_t)$ acts trivially on its cotangent space. The obstruction to positive grading therefore lies in the action on the local algebra, rather than in the semisimple quotient alone.

We also settle the absence of negative weight derivations for weighted homogeneous new moduli algebras. Ma--Yau--Zuo formulated this conjecture and proved low-dimensional cases in \cite{MYZ2020}; further results for quotients by Hessian minors appear in \cite{MYZ2023}. Theorem~\ref{thm:main-negative} follows from the Jacobian-algebra theorem of Chen--Liu--Yau--Zuo \cite{CLYZ2026}, the known comparison sequence, and a weight-preserving splitting argument.

The comparison sequence itself, including the kernel and cokernel representatives and their degrees, comes from Chen--Hussain--Yau--Zuo \cite{CHYZ2020} and Liu--Yau \cite{LY2026}. We recall it in Theorem~\ref{thm:graded-sequence}. We strengthen its cokernel-degree estimate to strict positivity in at least three variables and classify all degree-zero cases in two variables. Together with the characterization by Ma--Yau--Zhu--Zuo \cite{MYZZ2024}, the vanishing theorem turns Main Theorem~\ref{thm:local-criterion} into the quasihomogeneity criterion of Corollary~\ref{thm:main-micro}.

After the preliminaries, Sections~\ref{sec:local} and~\ref{sec:socle-extensions} prove Main Theorems~\ref{thm:local-criterion} and~\ref{thm:main-socle}. Sections~\ref{sec:sequence}--\ref{sec:solvable} treat the comparison, negative derivations, and Main Theorem~\ref{thm:main-solvable}. Section~\ref{sec:micro} applies the criterion to new moduli algebras. Section~\ref{sec:Tjurina-extensions} gives the applications to trivial extensions of Tjurina algebras.

\section{Preliminaries}\label{sec:prelim}

All algebras and derivations are over $\C$. Commutative algebras are unital, and local algebras have residue field $\C$. A connected positive grading means $R=R_0\oplus\bigoplus_{r>0}R_r$ with $R_0=\C$ and integer degrees. For a finite-dimensional local algebra $R$ with maximal ideal $\n$, we use
\[
 \Soc(R)=\Ann_R(\n).
\]
If $R\ne\C$, its socle is contained in $\n$.

We recall the standard preservation properties for the maximal ideal and the socle. Preservation of powers follows from the Leibniz rule.

\begin{lemma}[{\cite{LY2026}}]\label{lem:characteristic}
Every derivation of a finite-dimensional local algebra $R$ preserves its maximal ideal, its powers, and its socle.
\end{lemma}

We use the standard complete-intersection socle theorem of Scheja--Storch \cite{SS1975}: if $f$ has an isolated critical point, then $M(f)=\OO_n/J_f$ is an Artinian Gorenstein algebra and
\begin{equation}\label{eq:hessian-socle}
 \Soc(M(f))=\C\overline{h_f}.
\end{equation}
In particular, the displayed Hessian class is nonzero.

The following equality follows from Saito's criterion \cite{Saito1971} and the one-dimensional socle of the Jacobian algebra.

\begin{lemma}[{\cite{DS2015}}]\label{lem:nonqh}
If $f$ is not quasihomogeneous, then $A^*(f)=A(f)$.
\end{lemma}

Liu--Yau prove contact invariance and invariance under quadratic suspension.

\begin{lemma}[{\cite{LY2026}}]\label{lem:invariance}
The isomorphism class of $A^*(f)$ is invariant under analytic changes of coordinates, multiplication of $f$ by a unit, and addition or removal of nondegenerate quadratic variables.
\end{lemma}

Suppose now that $f\in P=\C[x_1,\ldots,x_n]$ is weighted homogeneous with weights $w_i>0$ and degree $d$, and has an isolated critical point at the origin. The Jacobian algebra is finite-dimensional and agrees with its analytic version. Euler's identity gives $f\in J_f$, so we write
\begin{equation}\label{eq:MBS}
 M=P/J_f=A(f),\quad S=\Soc(M)=\C h,\quad B=M/S=A^*(f),
\end{equation}
where $h$ denotes the class of $h_f$. The homogeneous regular sequence $f_1,\ldots,f_n$ gives
\begin{equation}\label{eq:hilb-M}
 \Hilb_M(t)=\prod_{i=1}^n\frac{1-t^{d-w_i}}{1-t^{w_i}}.
\end{equation}
Its top degree is $\sigma=nd-2\sum_iw_i$, and
\begin{equation}\label{eq:top}
 M_\sigma=S,\qquad M_q=0\ (q>\sigma),\qquad B_q=0\ (q\geq\sigma).
\end{equation}

For a graded algebra $R$, a derivation $D$ has degree $q$ if $D(R_j)\subseteq R_{j+q}$ for every $j$. The bracket adds degrees. We write
\[
 \Der(R)_{<0}=\bigoplus_{q<0}\Der(R)_q.
\]
For a graded module $V$, the notation $V\sh{a}$ means $(V\sh{a})_q=V_{q-a}$. Thus a copy of $\C\sh{a}$ is concentrated in degree $a$.

\section{Positive gradings of local algebras}\label{sec:local}

This section concerns arbitrary nonzero finite-dimensional local commutative $\C$-algebras. Let $B$ be such an algebra, with maximal ideal $\n$, and put
\[
 S=\Soc(B),\quad S_1=S\cap\n,\quad
 T=\n/\n^2,\quad Q=S_1/(S\cap\n^2)\subseteq T,
 \quad\mathfrak g=\Der(B).
\]
The subspace $Q$ consists of cotangent directions represented by socle elements. It is preserved by every derivation, by Lemma~\ref{lem:characteristic}. For $B=\C$, both $T$ and $Q$ are zero.

The next lemma records the elementary construction of socle-valued derivations from linear maps on the cotangent space.

\begin{lemma}\label{lem:socle-derivations}
If $B\ne\C$, every linear map $\phi:T\to S$ defines a derivation
\[
 D_\phi(c+a)=\phi(a\bmod\n^2),\qquad c\in\C,\ a\in\n.
\]
This gives a natural inclusion $\Hom(T,S)\subseteq\Der(B)$. Also, $sD=0$ for every $s\in S$ and $D\in\Der(B)$.
\end{lemma}
\begin{proof}
For $a,b\in\n$, the image of $ab$ in $T$ is zero, whereas $a\phi(b)=b\phi(a)=0$ because $\phi$ takes values in the socle. This proves the Leibniz rule; constants cause no further condition. The inclusion is injective. For the last assertion, $D(B)\subseteq\n$ by Lemma~\ref{lem:characteristic}, and $S\n=0$.
\end{proof}

We recall the standard Jordan-decomposition properties for derivations.

\begin{lemma}[{\cite{Humphreys1972}}]\label{lem:Jordan}
Let $E\in\Der(B)$ and let $E=E_s+E_n$ be its Jordan decomposition as a linear endomorphism of $B$. Then $E_s,E_n\in\Der(B)$. If $\ad E$ is semisimple on $\mathfrak g$, then
\begin{equation}\label{eq:ad-Jordan}
 \ad E_s=\ad E,\qquad \ad E_n=0\quad\text{on }\mathfrak g.
\end{equation}
\end{lemma}
\begin{proof}
The Jordan components of a derivation are derivations by the cited result. On $\End(B)$, $\ad E_s$ is semisimple and $\ad E_n$ is nilpotent, and they commute. Their restrictions to the invariant subspace $\mathfrak g$ give the Jordan decomposition of $\ad E$. Its nilpotent part is zero under the stated hypothesis.
\end{proof}

For $E\in\mathfrak g$, recall $T_E(a)=[E,aE]=E(a)E$. This is a linear map on $\n$, and $S_1\subseteq\ker T_E$.

The following criterion extends the argument of \cite[Theorem~3.2]{XY1996} and \cite[Theorem~B]{MYZZ2024} to arbitrary finite-dimensional local algebras. We impose the cotangent condition modulo the socle and recover the remaining weights using socle-valued derivations. Passage to $E_s$ removes the centerless hypothesis.

\begin{proof}[Proof of Main Theorem~\ref{thm:local-criterion}]
Assume (i), and let $E$ be its Euler derivation, so $E|_{B_r}=r\,\mathrm{id}$. Its adjoint action is semisimple with nonnegative integer eigenvalues by the assumption on derivations. Since $E$ is invertible on $\n$, one has $E(B)=\n$ and hence
\begin{equation}\label{eq:ann-E}
 \Ann_B(E)=\{a\in B:aE=0\}=\Ann_B(\n)=S.
\end{equation}
The socle is graded. Therefore $E(a)\in S$ for $a\in\n$ if and only if $a\in S_1$. The formula $T_E(a)=E(a)E$ and \eqref{eq:ann-E} now give
\[
 \ker T_E=S_1,
\]
which implies \eqref{eq:kernel-condition}. This also covers $B=\C$, where $\n=0$ and $E=0$.

Conversely, suppose (ii). If $B=\C$, the result is immediate. We may assume $B\ne\C$, so $S\subseteq\n$. By Lemma~\ref{lem:Jordan}, $E_s$ is a derivation and
\[
 \ad E_s=\ad E.
\]
All subspaces used to define $T$ and $Q$ are preserved by $E_s$. Choose an $E_s$-eigenbasis of $T$ adapted to $Q$. Semisimplicity gives eigenvector lifts in $\n$; for basis vectors of $Q$, choose the lifts in $S$. Let
\[
 W=T/Q=\n/(\n^2+S).
\]

Suppose first that $W\ne0$. Let $a\in\n$ be an eigenvector lifting one of the basis vectors outside $Q$, and write $E_s(a)=\alpha a$. Then $a\notin\n^2+S$, so \eqref{eq:kernel-condition} implies $T_E(a)\ne0$. Since $aE$ is a derivation, Lemma~\ref{lem:Jordan} gives $[E,aE]=[E_s,aE]$. Also $[E_s,E]=0$, so
\[
 [E,aE]=[E_s,aE]=\alpha aE.
\]
Thus $aE$ is a nonzero eigenvector of $\ad E$ and its eigenvalue $\alpha$ is not zero. Condition (ii) forces $\alpha\in\Z_{>0}$. The same argument works for every chosen basis vector of $W$.

It remains to determine the weights on $Q$. Fix one of the positive cotangent eigenvalues $\alpha$ just obtained, and let $\beta$ be an eigenvalue on $Q$. Choose a nonzero eigenvector $s\in S$ representing a corresponding vector of $Q$. Let $\phi:T\to S$ send an $\alpha$-eigenbasis vector to $s$ and all other chosen basis vectors to zero. The nonzero derivation $D_\phi$ from Lemma~\ref{lem:socle-derivations} satisfies
\[
 [E_s,D_\phi]=(\beta-\alpha)D_\phi.
\]
Hence $\beta-\alpha\in\Z_{\geq0}$, and therefore $\beta\in\Z_{>0}$. All eigenvalues of $E_s$ on $T$ are now positive integers.

Choose eigenvector lifts $a_1,\ldots,a_e\in\n$ of this eigenbasis of $T$. They generate $B$ as a $\C$-algebra: successive reduction modulo powers of the nilpotent ideal $\n$ expresses every element as a polynomial in them. Their weights are positive integers, so every nonconstant monomial has positive weight. The eigenspace decomposition of $E_s$ therefore gives
\[
 B=\C\oplus\bigoplus_{r>0}B_r.
\]
The induced grading on derivations is the eigenspace decomposition of $\ad E_s=\ad E$, whose eigenvalues are nonnegative integers.

Finally, suppose $W=0$. Then $\n=\n^2+S$, and multiplication by $\n$ gives $\n^2=\n^3$. Nilpotence forces $\n^2=0$. The grading $B_0=\C$, $B_1=\n$ is positive, and every derivation is an endomorphism of $\n$ of degree zero. This proves (i). It also shows that $\n^2\ne0$ implies $W\ne0$, so in that case the preceding construction uses $E_s$ itself.
\end{proof}

The proof of Main Theorem~\ref{thm:local-criterion} gives the following construction.

\begin{corollary}\label{cor:constructive}
Under condition \textup{(ii)} of Main Theorem~\ref{thm:local-criterion}, a positive Euler derivation can be constructed as follows:
\begin{enumerate}
\item if $\n^2\ne0$, take the semisimple part $E_s$ of $E$;
\item if $\n^2=0$, take the derivation that is zero on $\C$ and the identity on $\n$.
\end{enumerate}
In both cases the induced grading on $\Der(B)$ has no negative part.
\end{corollary}

\begin{remark}\label{rem:quotient-map-warning}
Condition \eqref{eq:kernel-condition} is a finite-dimensional linear-algebra test once $E$ is specified. Equivalently, for every $a\in\n\setminus(\n^2+S_1)$, one has $aE\notin\ker(\ad E)$. The formulation uses $T_E$ on $\n$. The map $a\mapsto aE\bmod\ker(\ad E)$ factors through $\n/(\n^2+S_1)$ exactly when $\n^2E\subseteq\ker(\ad E)$. Condition \eqref{eq:kernel-condition} does not imply this inclusion. For example, take $B=\C[t]/(t^4)$ and $E=t\partial_t$. Then $\ker T_E=\C t^3=\Soc(B)$, but $[E,t^2E]=2t^2E\ne0$.
\end{remark}

\section{Socle directions and positive gradings}\label{sec:socle-extensions}

A socle element outside the square of the maximal ideal is a generator whose products with all other generators vanish. The following decomposition separates these directions from the remaining multiplication.

\begin{lemma}\label{lem:socle-splitting}
Let $B$ be a nonzero finite-dimensional local commutative algebra with maximal ideal $\n$, and put
\[
 r=\dim_\C\frac{\Soc(B)\cap\n}{\Soc(B)\cap\n^2}.
\]
There is a subalgebra $R=\C\oplus\m\subseteq B$ and a vector space $V\subseteq\Soc(B)\cap\n$ such that
\[
 B=R\oplus V,\qquad \dim V=r,\qquad \m V=V^2=0.
\]
Either $R=\C$, or $\Soc(R)\subseteq\m^2$. The isomorphism class of $R$ is determined by $B$. Every positive grading of $B$ is carried by an algebra automorphism to one preserving $R$ and $V$.
\end{lemma}
\begin{proof}
The case $B=\C$ is immediate. Otherwise choose a complement $V$ to $\Soc(B)\cap\n^2$ in $\Soc(B)$, and choose a complement $\m$ to $V$ in $\n$ containing $\n^2$. Products in $\m$ lie in $\n^2\subseteq\m$, so $R=\C\oplus\m$ is a subalgebra. Moreover, $\m^2=\n^2$ and $\m V=V^2=0$. If $R\ne\C$, an element of $\Soc(R)$ lies in $\m$ and annihilates both $\m$ and $V$. Hence
\[
 \Soc(R)=\Soc(B)\cap\m=\Soc(B)\cap\n^2\subseteq\m^2.
\]

Consider another such decomposition $B=R'\oplus V'$. If $\n^2=0$, then $V=V'=\n$ and $R=R'=\C$. Otherwise $R\ne\C$, and $V'$ is the graph of a linear map $F:V\to\Soc(R)$. The map fixing $R$ and sending $v$ to $v+F(v)$ is an algebra automorphism. After applying its inverse, we may assume $V'=V$. Projection along $V$ restricts to an algebra isomorphism $R'\to R$. Thus $R'$ is the graph of a linear map $h:R\to V$ with $h(1)=0$ and $h(\m^2)=0$. The map $a+v\mapsto a+h(a)+v$ is an automorphism, because
\[
 h(ab)=\bar a h(b)+\bar b h(a).
\]
This proves that the decompositions are conjugate and that the isomorphism class of $R$ is unique.

For a positive grading, $\n$, $\n^2$, and $\Soc(B)$ are graded. Choose both complements to be graded. The conjugacy just proved carries this graded decomposition to the fixed one.
\end{proof}

We use $R$ for the algebra obtained after removing these socle directions. Assume now $R\ne\C$, $S=\Soc(R)\subseteq\m^2$, $T=\m/\m^2$, and $B=R\ltimes V$ with $r=\dim V\geq1$.

The standard formula for derivations of a trivial extension specializes as follows. We include the specialization to identify the degrees and brackets used in Main Theorem~\ref{thm:main-socle}.

\begin{lemma}[{\cite{MMV2017}}]\label{lem:socle-extension-derivations}
Every derivation of $B$ has a unique expression
\[
 D(a+v)=d(a)+F(v)+C([a])+G(v),
\]
where $d\in\Der(R)$, $F\in\Hom(V,S)$, $C\in\Hom(T,V)$, $G\in\End(V)$, and $[a]$ is the class of the maximal-ideal component of $a$ in $T$. Thus
\begin{equation}\label{eq:extension-blocks}
 \Der(B)=\Der(R)\oplus\End(V)\oplus\Hom(T,V)\oplus\Hom(V,S)
\end{equation}
as vector spaces, and as graded vector spaces when $R$ and $V$ are graded.
\end{lemma}
\begin{proof}
A derivation preserves the maximal ideal and the socle. Its $R$-component on $R$ is a derivation $d$ of $R$. Its $V$-component on $R$ vanishes on $1$ and $\m^2$, giving $C$. For $v\in V$ and $a\in\m$, the identity $D(av)=0$ shows that the $R$-component of $D(v)$ lies in $S$, giving $F$. Its $V$-component on $V$ is an arbitrary endomorphism $G$. Conversely, all four types satisfy the Leibniz rule, since $\m V=V^2=\m S=0$. The projections give uniqueness.
\end{proof}

\begin{proof}[Proof of Main Theorem~\ref{thm:main-socle}]
Lemma~\ref{lem:socle-splitting} shows that every positive grading can be transported to one preserving $R$ and $V$. Apply \eqref{eq:extension-blocks}. If $V$ has nonzero components in degrees $c<c'$, a linear map from $V_{c'}$ to $V_c$ is a negative derivation. Thus $\End(V)$ has no negative part exactly when $V$ is concentrated in one degree $c$. Then $\Hom(T_a,V)$ has degree $c-a$, and $\Hom(V,S_b)$ has degree $b-c$. This proves the stated necessary and sufficient conditions.

Every linear map $T\to S$ is a derivation of $R$, by Lemma~\ref{lem:socle-derivations}. If $\Der(R)$ has no negative part, then $b-a\geq0$ for every occurring degree $a$ of $T$ and $b$ of $S$. The interval for $c$ is therefore nonempty. This proves (i).

For (ii), let $H=\Hom(T,S)\subseteq\Der(R)$. Since $S\subseteq\m^2$, every element of $H$ vanishes on $S$ and $\m^2$. Derivations preserve these spaces, so $H$ is an abelian ideal of $\Der(R)$. The map
\[
 \pi:\Der(B)\longrightarrow(\Der(R)/H)\oplus\gl(V),\qquad
 (d,G,C,F)\longmapsto(d\bmod H,G)
\]
is a surjective Lie homomorphism. Indeed, the off-diagonal contribution to the $R$-block of a commutator is $FC'-F'C\in H$. The corresponding $V$-block contribution is zero because $C$ and $C'$ vanish on $S\subseteq\m^2$. Its kernel is
\[
 N=H\oplus\Hom(T,V)\oplus\Hom(V,S).
\]
The only possibly nonzero brackets between the last two summands are $[F,C]=FC\in H$, and $H$ commutes with both. Hence $N$ is nilpotent of class at most two. Quotienting by this solvable ideal leaves the semisimple quotient unchanged. Since $H$ is solvable and the radical of $\gl(V)$ consists of scalars, (ii) follows.
\end{proof}

For $R=\C$, the algebra $B=\C\oplus V$ has square-zero maximal ideal and $\Der(B)=\End(V)$. Its positive gradings without negative derivations are exactly those for which $V$ is concentrated in one positive degree. Thus Lemma~\ref{lem:socle-splitting} and Main Theorem~\ref{thm:main-socle} also cover algebras whose entire cotangent space comes from the socle.

\begin{corollary}\label{cor:socle-extension-consequences}
Under the hypotheses of Main Theorem~\ref{thm:main-socle}, $\Der(B)$ is solvable if and only if $\Der(R)$ is solvable and $r=1$. For an admissible grading with $V$ in degree $c$, its Hilbert polynomial is
\[
 P_{\Der(B)}(t)=P_{\Der(R)}(t)+r^2
 +rt^cP_T(t^{-1})+rt^{-c}P_S(t),
\]
where $P_W(t)=\sum_j\dim_\C(W_j)t^j$ for any graded vector space $W$.
\end{corollary}
\begin{proof}
The solvability assertion follows from part (ii), since $r\geq1$. The Hilbert polynomial follows by taking graded dimensions in \eqref{eq:extension-blocks}.
\end{proof}

\section{The graded socle-quotient sequence}\label{sec:sequence}

Let $f$ be weighted homogeneous with an isolated critical point, $n\geq2$, and $\mult(f)\geq3$. Retain \eqref{eq:MBS}, write $H=(f_{ij})$, and put
\[
 \kappa_i=\sigma-w_i,\qquad \epsilon_i=\sigma-d+w_i.
\]
The following comparison is due to Liu--Yau. Its adjugate-Hessian representatives and their degrees already occur in Chen--Hussain--Yau--Zuo \cite{CHYZ2020}.

\begin{theorem}[{\cite{LY2026}}]\label{thm:graded-sequence}
There is an exact sequence of graded vector spaces
\begin{equation}\label{eq:graded-sequence}
 0\longrightarrow\bigoplus_i\C\sh{\kappa_i}
 \longrightarrow\Der(M)\xrightarrow{\rho}\Der(B)
 \xrightarrow{\delta}\bigoplus_i\C\sh{\epsilon_i}
 \longrightarrow0.
\end{equation}
The first term has basis $h\partial_{x_i}$. The last term is represented by the classes of
\begin{equation}\label{eq:cramer}
 D_i=\sum_j\overline{\adj(H)_{ji}}\partial_{x_j}.
\end{equation}
The map $\rho$ is the homomorphism of graded Lie algebras induced by $M\to B$.
\end{theorem}

To read the grading in the cited sequence, note that $\deg h=\sigma$ and
\[
 \deg\adj(H)_{ji}=\sigma-d+w_j+w_i.
\]
Thus the displayed kernel and cokernel representatives have degrees $\kappa_i$ and $\epsilon_i$, respectively. The connecting map also has a direct description. Given $D\in\Der(B)$, lift its coefficient vector to $\widetilde u\in M^n$ and write
\[
 H\widetilde u=(c_i h)_i,\qquad c_i\in\C.
\]
Then $\delta(D)=(c_i)_i$ in the shifted copies of $\C$. This is independent of the lift because $H$ annihilates the socle, and $H\adj(H)=hI_n$ gives $\delta(D_i)$ equal to the $i$-th basis vector.

Chen et al. proved that the cokernel degrees are nonnegative. We retain the following estimate to determine when the kernel and cokernel have no degree-zero part.

\begin{lemma}[{\cite{CHYZ2020}}]\label{lem:weights}
Put $a=\max_i w_i$. Then $d>2a$. Moreover,
\[
 \epsilon_p=\sigma-d+w_p\geq0,\qquad
 \kappa_p=\sigma-w_p>0
\]
for every $p$. If $n\geq3$, then every $\epsilon_p$ is strictly positive.
\end{lemma}
\begin{proof}
Choose $r$ with $w_r=a$. Isolation of the critical point implies that $f$ contains a monomial $x_r^k x_j$ for some $j$ and $k\geq2$. Otherwise all first partial derivatives would vanish identically on the $x_r$-axis. The case $j=r$ includes a pure power. Hence
\[
 d=ka+w_j\geq2a+w_j>2a.
\]
Set $W=\sum_iw_i$. For every $p$,
\begin{align*}
 \epsilon_p
 &=(n-1)d-2W+w_p\\
 &\geq 2(n-1)a-\bigl(2W-w_j-w_p\bigr)+(n-2)w_j\\
 &\geq(n-2)w_j.
\end{align*}
Indeed, $2W-w_j-w_p$ is a sum of $2n-2$ weights, counted with multiplicity, each at most $a$. This proves the assertions about $\epsilon_p$. Finally,
\[
 \kappa_p=\epsilon_p+d-2w_p>0.
\]
\end{proof}

Taking graded dimensions in Liu--Yau's sequence and applying Lemma~\ref{lem:weights} gives the next corollary. The total-dimension equality is already proved by Liu--Yau.

\begin{corollary}[{\cite{LY2026}}]\label{cor:hilbert}
For $P_{\mathfrak g}(t)=\sum_q\dim_\C(\mathfrak g_q)t^q$, one has
\begin{equation}\label{eq:hilbert-difference}
 P_{\Der(B)}(t)-P_{\Der(M)}(t)
 =\sum_i t^{\epsilon_i}-\sum_i t^{\kappa_i}.
\end{equation}
In particular, $\dim\Der(B)=\dim\Der(M)$. Furthermore,
\[
 \max_i\epsilon_i<\min_i\kappa_i.
\]
\end{corollary}
\begin{proof}
The Hilbert-polynomial identity follows by taking graded dimensions in \eqref{eq:graded-sequence}. Both sums have $n$ terms. For the last assertion, Lemma~\ref{lem:weights} gives
\[
 \max_i\epsilon_i=\sigma-d+a<\sigma-a=\min_i\kappa_i.
\]
\end{proof}

\section{Negative derivations and quadratic variables}\label{sec:negative}

Theorem~\ref{thm:graded-sequence} and Lemma~\ref{lem:weights} immediately give the following comparison.

\begin{corollary}\label{cor:negative-comparison}
Under the assumptions of Theorem~\ref{thm:graded-sequence}, $\rho$ induces an isomorphism
\[
 \Der(M)_{<0}\cong\Der(B)_{<0}
\]
of graded Lie algebras. If $n\geq3$, it also induces an isomorphism in degree zero.
\end{corollary}
\begin{proof}
Neither end term of \eqref{eq:graded-sequence} has negative degree. When $n\geq3$, neither has degree zero. The maps are induced by the graded Lie homomorphism $\rho$.
\end{proof}

We use the following Jacobian-algebra theorem of Chen--Liu--Yau--Zuo.

\begin{theorem}[{\cite{CLYZ2026}}]\label{thm:CLYZ}

Let $f$ be a weighted homogeneous polynomial for positive integer weights over a field of characteristic zero. If its Jacobian algebra is finite-dimensional, then that algebra has no nonzero negative weight derivations.
\end{theorem}

The cited result is the ordinary splitting lemma. We give a weight-preserving version to retain the specified grading when removing quadratic variables.

\begin{lemma}[{\cite{Perepechko2014}}]\label{lem:graded-splitting}
Let $f\in\C[x_1,\ldots,x_n]\cap\m^2$ be weighted homogeneous for positive weights. There is a weight-preserving polynomial change of coordinates after which
\[
 f=q(z)+g(y),
\]
where $q$ is a nondegenerate quadratic form on the $z$-variables and either $g=0$ with no $y$-variables or $g\in(y)^3$. If $f$ has an isolated critical point, then so does $g$ whenever $y$ is nonempty. There are graded algebra isomorphisms
\[
 M(f)\cong M(g),\qquad M(f)/\Soc(M(f))\cong M(g)/\Soc(M(g)).
\]
When no $y$-variables remain, $M(g)$ means $\C$.
\end{lemma}
\begin{proof}
The quadratic part of $f$ pairs only variables whose weights sum to $d$. Its radical is therefore a graded subspace. Choose a graded complement to the radical, using linear transformations within equal-weight spaces. In the resulting coordinates the quadratic part is a nondegenerate weighted quadratic form $q(z)$, and the remaining variables are $y$. The form $q$ pairs variables of weights $w$ and $d-w$.

We eliminate terms involving $z$ in increasing ordinary degree. Suppose the terms of ordinary degree less than $k$ already have the desired form, where $k\geq3$. Let $R_k$ be the degree-$k$ part involving at least one $z$-variable. Since the partial derivatives of $q$ form a basis of the linear span of the $z$-variables, we can write
\[
 R_k=\sum_i q_{z_i}b_i,
\]
where $b_i$ has ordinary degree $k-1$ and weighted degree $\wt(z_i)$. The change $z_i\mapsto z_i-b_i$ removes $R_k$ and changes only terms of larger ordinary degree. It preserves weights and is tangent to the identity.

Every monomial in a nonlinear polynomial of weight $\wt(z_i)$ involves only variables of strictly smaller weight. Thus each such change is triangular when variables are ordered by weight and has a polynomial inverse. Since a monomial of weight $d$ has ordinary degree at most $d/\min_iw_i$, the procedure terminates after finitely many steps. It produces $q(z)+g(y)$ with the asserted properties.

The chain rule identifies Jacobian algebras under the coordinate change. The equations $q_{z_i}=0$ then eliminate all $z$-variables and give the graded isomorphism $M(f)\cong M(g)$. Finiteness proves isolation for $g$. Any algebra isomorphism preserves the socle, which proves the second isomorphism.
\end{proof}

\begin{theorem}\label{thm:main-negative}
Let $f\in\C[x_1,\ldots,x_n]$ be weighted homogeneous for positive integer weights and have an isolated critical point at the origin. Then
\[
 \Der(A^*(f))_q=0\qquad(q<0).
\]
If $n\geq2$ and $\mult(f)\geq3$, the quotient map induces a natural isomorphism
\[
 \Der(M(f))_{<0}\ \cong\ \Der(A^*(f))_{<0}
\]
of graded Lie algebras.
\end{theorem}

\begin{proof}
For $n\geq2$ and $\mult(f)\geq3$, combine Corollary~\ref{cor:negative-comparison} with Theorem~\ref{thm:CLYZ}. The isomorphism follows from the comparison sequence, and vanishing follows from Theorem~\ref{thm:CLYZ}.

In general apply Lemma~\ref{lem:graded-splitting}. If the residual polynomial has at least two variables, the preceding argument applies. If it has one variable, it is a nonzero scalar multiple of $t^{r+1}$ for $r\geq2$, and
\[
 M(g)=\C[t]/(t^r),\qquad A^*(g)=\C[t]/(t^{r-1}).
\]
For $r=2$, the latter algebra is $\C$ and has no derivations. For $r\geq3$, its derivations have basis
\[
 t^j\partial_t,\qquad 1\leq j\leq r-2,
\]
of degrees $(j-1)\wt(t)\geq0$. If no variables remain, $M(f)=\C$, its socle quotient is zero, and the assertion follows by our convention. All algebra isomorphisms used here preserve the original weights.
\end{proof}

\begin{remark}
In one variable the comparison has a different form. For $f=t^{r+1}$, $r\geq2$, one has
\[
 P_{\Der(A^*(f))}(t)-P_{\Der(M(f))}(t)
 =-t^{(r-2)\wt(t)}.
\]
The quotient loses the single derivation $t^{r-1}\partial_t$. Quadratic variables are removed before applying the comparison sequence.
\end{remark}

\section{Degree zero and solvability}\label{sec:solvable}

We now classify the degree-zero cases in the known cokernel-degree formula. This classification, together with the strict estimate in Lemma~\ref{lem:weights}, gives the refinement of the comparison used in this paper.

\begin{proposition}\label{prop:zero-classification}
Let $f$ be weighted homogeneous with an isolated critical point, $n\geq2$, and $\mult(f)\geq3$. If $n\geq3$, then $\coker(\rho)_0=0$. If $n=2$, then
\[
 \dim\coker(\rho)_0=
 \begin{cases}
 2,& f\text{ is of type }D_4,\\
 1,& f\text{ is of type }D_k\text{ for }k\geq5,\\
 0,& \text{otherwise}.
 \end{cases}
\]
Here the normal forms are obtained by weight-preserving changes of coordinates, with rescaling of nonzero coefficients.
\end{proposition}
\begin{proof}
The case $n\geq3$ is Lemma~\ref{lem:weights}. For $n=2$, write $\wt(x)=a\geq b=\wt(y)$. The same axis argument gives $d\geq2a+b$. The two cokernel degrees are
\[
 \epsilon_x=d-a-2b,\qquad \epsilon_y=d-2a-b.
\]
At least one is zero precisely when $d=2a+b$.

If $a=b$, then $f$ is an ordinary homogeneous cubic. Isolation implies that its three linear factors are distinct. An invertible linear change carries these factors to those of $x^2y+y^3$, the $D_4$ normal form. Both cokernel degrees are zero.

Suppose $a>b$ and $d=2a+b$. The only possible monomials are
\[
 x^2y,\qquad xy^u\ \text{with }u=1+a/b,\qquad
 y^v\ \text{with }v=1+2a/b,
\]
where the last two appear only when their exponents are integers. The coefficient of $x^2y$ must be nonzero, since otherwise the gradient vanishes along the $x$-axis. If the middle term is present, completing the square by a weight-preserving change $x\mapsto x+c y^{u-1}$ removes it. The remaining $y^v$ coefficient must be nonzero for isolation. Thus $v$ is an integer and, after rescaling,
\[
 f=x^2y+y^v=x^2y+y^{k-1},\qquad k=v+1\geq5.
\]
Contact equivalence preserves the factor multiplicities of the cubic part. A coordinate change acts on this part through its invertible linear part, and multiplication by a unit contributes its nonzero constant term.

Conversely, suppose that $f$ is analytically of type $D_4$. Its ordinary cubic part is a product of three distinct linear forms. The connected grading action preserves each of their lines, and hence acts by scalars on the two-dimensional space of linear forms. Thus the two weights are equal and both cokernel degrees are zero.

If $f$ is analytically of type $D_k$, $k\geq5$, its cubic part has one double factor and one simple factor. Their lines are preserved by the grading action, so eigenvector coordinates give cubic part $x^2y$. Write $a=\wt(x)$ and $b=\wt(y)$; then $d=2a+b$. If $a<b$, the axis argument for $y$ would give $d\geq2b+a>2a+b$, a contradiction. If $a=b$, the whole polynomial would be the nonisolated cubic $x^2y$. Hence $a>b$, and the two cokernel degrees are $a-b>0$ and $0$. Thus the cokernel dimension is determined for the original grading.
\end{proof}

The following $D_k$ calculation is the specialization $a_1=2$, $a_2=k-1$ of the cited result. We include its grading.

\begin{proposition}[{\cite{CHYZ2020}}]\label{prop:Dk}
For $f=x^2y+y^{k-1}$, $k\geq4$, put $m=k-2$. Then
\begin{equation}\label{eq:Dk-B}
 A^*(f)\cong B_m=\C[x,y]/(x^2,xy,y^m).
\end{equation}
For $m=2$, $\Der(B_m)\cong\gl_2(\C)$. For $m\geq3$, give $x,y$ weights $m,2$. A basis of $\Der(B_m)$ is
\begin{equation}\label{eq:Dk-basis}
 X=x\partial_x,\quad Y_j=y^j\partial_y\ (1\leq j\leq m-1),
 \quad U=y^{m-1}\partial_x,\quad V=x\partial_y.
\end{equation}
Its degree-zero part is the abelian algebra $\C X\oplus\C Y_1$, and all other basis elements have positive degree.
\end{proposition}
\begin{proof}
The Jacobian relations are $2xy=0$ and $x^2+(m+1)y^m=0$. The Hessian determinant is
\[
 2m(m+1)y^m-4x^2,
\]
whose class modulo the Jacobian ideal is $2(m+1)(m+2)y^m$. This gives \eqref{eq:Dk-B}.

For $m=2$, the maximal ideal has square zero and dimension two. Every linear endomorphism of that ideal extends uniquely to a derivation, giving $\gl_2(\C)$.

For $m\geq3$, the basis in the cited calculation specializes to \eqref{eq:Dk-basis}. The degrees are
\[
 \deg X=\deg Y_1=0,\quad \deg Y_j=2(j-1),\quad
 \deg U=\deg V=m-2>0.
\]
Finally, $X$ and $Y_1$ commute.
\end{proof}

We deduce the following statement about socle quotients from Schulze's criterion and Perepechko's extremal classification. The proof gives the specialization needed here.

\begin{proposition}[{\cite{Perepechko2014}}]\label{prop:ci-socle-solvable}
Let $R$ be an Artinian local complete intersection of embedding dimension $e\geq2$, and put $Q=R/\Soc(R)$. Then $\Der(Q)$ is solvable unless $e=2$ and $\dim_\C R=4$. In the exceptional case,
\[
 Q\cong\C[u,v]/(u,v)^2,\qquad \Der(Q)\cong\gl_2(\C).
\]
\end{proposition}
\begin{proof}
Write $\mathfrak r$ for the maximal ideal of $R$ and $S=\Soc(R)$. If $\mathfrak r^2=0$, then $\Soc(R)=\mathfrak r$ has dimension $e\geq2$, contradicting the Gorenstein property. Thus $\mathfrak r^2\ne0$. Every nonzero ideal of $R$ contains its one-dimensional socle, so $S\subseteq\mathfrak r^2$. Consequently, $Q$ has embedding dimension $e$, and
\[
 \Soc(Q)=\Ann_R(\mathfrak r^2)/S.
\]
Indeed, the class of $a\in R$ lies in $\Soc(Q)$ exactly when $\mathfrak r a\subseteq S$, or equivalently $\mathfrak r^2a=0$.
The perfect Gorenstein pairing identifies $\Ann_R(\mathfrak r^2)$ with the dual of $R/\mathfrak r^2$. Hence
\begin{equation}\label{eq:socle-quotient-type}
 \dim_\C\Soc(Q)=\dim_\C(R/\mathfrak r^2)-1=e.
\end{equation}

Choose a minimal complete-intersection presentation
\[
 R=\C[[z_1,\ldots,z_e]]/(g_1,\ldots,g_e),\qquad g_i\in(z)^2.
\]
A lift $h\in(z)^2$ of a socle generator gives $Q=\C[[z]]/I$ with $I=(g_1,\ldots,g_e,h)\subseteq(z)^2$. Thus $I$ has at most $e+1$ minimal generators. Suppose that $\Der(Q)$ is not solvable. Let $\ell=\max\{j:I\subseteq(z)^j\}\geq2$. Schulze's criterion \cite[Theorem 1]{Schulze2010} gives
\[
 e+\ell-1\leq\dim_\C I/(z)I\leq e+1.
\]
Hence $\ell=2$ and $I$ has exactly $e+1$ minimal generators. This is the extremal case of Perepechko's classification \cite[Theorem 3.1]{Perepechko2014}, which gives
\[
 Q\cong\bigl(\C[u,v]/(u,v)^2\bigr)\otimes_\C T,
\]
where $T$ is an Artinian local complete intersection on $e-2$ variables. The socle of this tensor product is
\[
 \Soc\bigl(\C[u,v]/(u,v)^2\bigr)\otimes_\C\Soc(T).
\]
Since the two factors have socle dimensions two and one, respectively, $\dim_\C\Soc(Q)=2$. Equation~\eqref{eq:socle-quotient-type} therefore gives $e=2$, so $T=\C$ and $\dim_\C R=4$.

Conversely, if $e=2$ and $\dim_\C R=4$, then $Q$ has dimension three and embedding dimension two. Its maximal ideal has square zero, so every endomorphism of that ideal is a derivation and $\Der(Q)\cong\gl_2(\C)$.
\end{proof}

\begin{proof}[Proof of Main Theorem~\ref{thm:main-solvable}]
If $f$ is not quasihomogeneous, Lemma~\ref{lem:nonqh} identifies $L^*(f)$ with $L(f)$, which is solvable by Yau's theorem \cite{Yau1991}; see also \cite[Corollary 4]{Schulze2010}.

Otherwise, choose a weighted homogeneous representative and remove its quadratic variables by Lemma~\ref{lem:graded-splitting}. These operations preserve $A^*(f)$ by Lemma~\ref{lem:invariance}. Let $g$ be the residual polynomial and $e$ its number of variables. For $e\geq2$, its Jacobian algebra $M(g)$ is an Artinian local complete intersection of embedding dimension $e$, and
\[
 A^*(g)=M(g)/\Soc(M(g)).
\]
Proposition~\ref{prop:ci-socle-solvable} proves solvability except when $e=2$ and $\dim_\C M(g)=4$. In that case, write the weights as $a\geq b>0$ and the degree as $d$. The axis argument in Lemma~\ref{lem:weights} gives $d\geq2a+b$, while \eqref{eq:hilb-M} gives
\[
 4=\dim_\C M(g)=\frac{(d-a)(d-b)}{ab}
 \geq2\left(\frac ab+1\right)\geq4.
\]
Equality forces $a=b$ and $d=3a$. Thus $g$ is a binary homogeneous cubic with three distinct linear factors, hence is linearly equivalent to $x^2y+y^3$. Proposition~\ref{prop:Dk} gives $L^*(g)\cong\gl_2(\C)$, with Levi factor $\slie_2(\C)$.

For $e=1$, the new moduli algebra is $\C[t]/(t^s)$ for some $s\geq1$. Its derivations have basis $t^j\partial_t$, $1\leq j\leq s-1$, and satisfy
\[
 [t^i\partial_t,t^j\partial_t]=(j-i)t^{i+j-1}\partial_t.
\]
The subspace with $j\geq2$ is a nilpotent ideal and the quotient has dimension at most one, so the Lie algebra is solvable. For $e=0$, the new moduli algebra and its derivation algebra are zero. This proves the classification, including quadratic suspensions.
\end{proof}

\begin{remark}
The exceptional behavior of $D_4$ is visible directly in the algebra: removing the socle leaves a two-dimensional square-zero maximal ideal, whose endomorphisms form $\gl_2(\C)$. For $D_k$, $k\geq5$, the extra degree-zero direction enlarges the Euler line to a two-dimensional abelian algebra. Thus a degree-zero cokernel does not by itself imply failure of solvability.
\end{remark}

\section{Microlocal characterization and examples}\label{sec:micro}

Ma--Yau--Zhu--Zuo characterized quasihomogeneity by positive gradings of the new moduli algebra.

\begin{theorem}[{\cite{MYZZ2024}}]\label{thm:MYZZ}

Let $f$ define an isolated hypersurface singularity and assume $A^*(f)\ne0$. Then $f$ is quasihomogeneous if and only if $A^*(f)$ is isomorphic to a connected positively graded finite-dimensional commutative algebra.
\end{theorem}

\begin{corollary}\label{thm:main-micro}
Let $f$ define a non-Morse isolated hypersurface singularity, and set $B=A^*(f)\ne0$. Then $f$ is quasihomogeneous if and only if there exists $E\in\Der(B)$ such that
\begin{enumerate}
\item $\ad E$ is semisimple and all its eigenvalues are nonnegative integers;
\item $\ker T_E\subseteq\n^2+(\Soc(B)\cap\n)$.
\end{enumerate}
\end{corollary}

\begin{proof}
If $f$ is quasihomogeneous, choose a weighted homogeneous representative. Its new moduli algebra has the induced positive grading, and Theorem~\ref{thm:main-negative} gives the absence of negative derivations. Apply (i)$\Rightarrow$(ii) of Main Theorem~\ref{thm:local-criterion} and transfer the resulting Euler derivation across the algebra isomorphism.

Conversely, the two hypotheses on $E$ give a connected positive grading of $B$ by Main Theorem~\ref{thm:local-criterion}. For at least two variables, Theorem~\ref{thm:MYZZ} implies that $f$ is quasihomogeneous. In one variable, write $f=t^r u(t)$ with $u(0)\ne0$; an analytic $r$-th root of $u$ gives a coordinate in which $f$ is a pure power.
\end{proof}

\subsection{The socle directions in type \texorpdfstring{$D_k$}{Dk}}

\begin{example}\label{ex:Dk-micro}
For $B_m$ in \eqref{eq:Dk-B}, $m\geq3$, one has
\[
 \Soc(B_m)=\C x\oplus\C y^{m-1},\qquad Q=\C\cdot\bar x\subseteq\n/\n^2.
\]
The Euler derivation for weights $(m,2)$ is
\[
 E=m x\partial_x+2y\partial_y.
\]
Since $x$ is a socle element, $xD=0$ for every derivation $D$ of $B_m$. Thus a condition requiring $aE$ to be nonzero modulo the degree-zero derivations for every $a\in\n\setminus\n^2$ fails for every possible $E$, by taking $a=x$.

Condition \eqref{eq:kernel-condition} allows this socle kernel. The remaining cotangent direction is represented by $y$, and
\[
 yE=2y^2\partial_y\ne0.
\]
More generally, the proof of Main Theorem~\ref{thm:local-criterion} gives $\ker T_E=\Soc(B_m)$. The missing weight of $x$ is recovered by a socle-valued derivation such as $V=x\partial_y$, whose degree is $m-2$. This is the explicit form of the relation $\beta-\alpha\geq0$ used in that proof.
\end{example}

\begin{example}\label{ex:D4-micro}
The binary cubic example with nonzero center appears in \cite[Remark~3.2]{MYZZ2024}. We apply the present criterion to it. For $D_4$, one has $B=\C\oplus\n$ with $\n^2=0$ and $\dim\n=2$. Hence $Q=\n$ and $\Der(B)=\gl(\n)$. Let $E$ be the identity on $\n$ and zero on constants. Then $E$ is central in $\Der(B)$ and $\ad E=0$. Also, $\n^2+S_1=\n$, so the kernel condition is automatic. The criterion therefore includes this example even though its derivation Lie algebra has a nonzero center and is not solvable.
\end{example}

\subsection{Lifting and the Euler direction}

\begin{example}\label{ex:Dk-lifting}
For $D_k$ with $m=k-2\geq3$, the two diagonal degree-zero derivations of $B_m$ are $x\partial_x$ and $y\partial_y$. A linear combination
\[
 D=\alpha x\partial_x+\beta y\partial_y
\]
lifts to the Jacobian algebra only if it preserves the relation $x^2+(m+1)y^m=0$. Its value on this relation, in the Jacobian algebra, is
\[
 (m+1)(m\beta-2\alpha)y^m.
\]
Adding socle-valued corrections to a chosen lift does not change its values on the Jacobian relations, because the Hessian annihilates the socle. The relation $xy=0$ is preserved automatically. Since $y^m$ spans the socle and is nonzero there, lifting is equivalent to
\[
 2\alpha=m\beta.
\]
This is exactly the Euler line. The second degree-zero direction appears after passing to the quotient by the socle. The connecting map in \eqref{eq:graded-sequence} records this failure of lifting.
\end{example}

The next calculation illustrates Corollary~\ref{cor:hilbert} in three variables.

\begin{example}\label{ex:cubic-three}
For $f=x^3+y^3+z^3$ with weights $(1,1,1)$, the Jacobian algebra is
\[
 M=\C[x,y,z]/(x^2,y^2,z^2),\qquad S=\C xyz.
\]
The annihilator of $x$ is $(x)$, and similarly for $y$ and $z$. Therefore
\[
 P_{\Der(M)}(t)=3+6t+3t^2.
\]
Now $\sigma=3$, all $\epsilon_i=1$, and all $\kappa_i=2$. The comparison formula gives
\[
 P_{\Der(B)}(t)=3+9t.
\]
The degree-zero algebra is unchanged. The new derivations occur in degree one, while the lost socle-valued derivations occur in degree two. Thus equal total dimensions are compatible with different graded dimensions.
\end{example}

\section{Socle extensions of Tjurina algebras}\label{sec:Tjurina-extensions}

For an isolated hypersurface germ $f\in\m^4\subset\OO_n$ and an integer $r\geq1$, set
\[
 B_r(f)=A(f)\ltimes\C^r.
\]
The added vectors are independent tangent directions of $\Spec B_r(f)$ whose products with the maximal ideal vanish. The multiplication on $A(f)$ remains unchanged. The next result determines both positive gradings and isomorphisms in this class.

\begin{theorem}\label{thm:Tjurina-extensions}
Let $f\in\m^4\subset\OO_n$ define an isolated hypersurface singularity, and let $r\geq1$.
\begin{enumerate}
\item The following conditions are equivalent: $f$ is quasihomogeneous; $B_r(f)$ admits a connected positive integer grading; $B_r(f)$ admits such a grading without negative derivations; $B_r(f)$ satisfies condition \textup{(ii)} of Main Theorem~\ref{thm:local-criterion}.
\item One has
\[
 \Der(B_r(f))/\operatorname{rad}\Der(B_r(f))\cong\slie_r(\C).
\]
\item If $g\in\m^4\subset\OO_m$ also has an isolated critical point, then $B_r(f)\cong B_s(g)$ if and only if $r=s$, $n=m$, and $f$ and $g$ are analytically equivalent.
\end{enumerate}
For $r\geq3$, $B_r(f)$ is not isomorphic to the new moduli algebra of any isolated hypersurface singularity.
\end{theorem}
\begin{proof}
Write $R=A(f)$ and let $\mathfrak r$ be its maximal ideal. Since $(f,J_f)\subseteq\m^3$, there are no relations of degree two. If an element of $\mathfrak r$ has a nonzero linear part $\ell$, its product with a coordinate of nonzero linear part has nonzero quadratic part. Such an element cannot lie in the socle. Therefore
\[
 \Soc(R)\subseteq\mathfrak r^2.
\]
Lemma~\ref{lem:socle-splitting} recovers $R$ up to isomorphism from $B_r(f)$. If the latter has a positive grading, choose the socle complement to be homogeneous. The quotient by that complement is isomorphic to $R$ and inherits a positive grading.

We claim that a positive grading on $A(f)$ forces quasihomogeneity. In one variable every isolated germ is analytically equivalent to a pure power. In at least two variables, if $f$ were not quasihomogeneous, Lemma~\ref{lem:nonqh} would give $A(f)=A^*(f)$. Theorem~\ref{thm:MYZZ} would then imply quasihomogeneity, a contradiction. Conversely, for quasihomogeneous $f$, choose a weighted homogeneous representative. Then $A(f)=M(f)$ has a positive grading without negative derivations by Theorem~\ref{thm:CLYZ}. Main Theorem~\ref{thm:main-socle} extends such a grading to $B_r(f)$. Main Theorem~\ref{thm:local-criterion} proves the last equivalence in (i).

Yau's theorem \cite{Yau1991} says that $\Der(A(f))$ is solvable. Main Theorem~\ref{thm:main-socle}(ii) now gives (ii).

The integer $r$ is intrinsic: it is the dimension of the image of the socle in the cotangent space. The remaining algebra recovered by Lemma~\ref{lem:socle-splitting} is $A(f)$, whose embedding dimension is $n$ because $(f,J_f)\subseteq\m^3$. An isomorphism $B_r(f)\cong B_s(g)$ therefore gives $r=s$, $n=m$, and $A(f)\cong A(g)$. The Mather--Yau theorem \cite{MY1982} gives analytic equivalence for $n\geq2$. For $n=1$, the dimension of $A(f)$ determines the order of the pure-power representative. The converse follows from contact invariance of the Tjurina algebra.

Finally, the semisimple quotient of a new Yau algebra is either zero or $\slie_2(\C)$ by Main Theorem~\ref{thm:main-solvable}. For $r\geq3$, neither is isomorphic to $\slie_r(\C)$. This proves the last assertion.
\end{proof}

The next family shows that the semisimple quotient alone cannot detect the existence of a positive grading. Its negative case can be checked directly on the defining relations.

\begin{proposition}\label{prop:parameter-family}
For $t\in\C$, let
\[
 f_t=x^5+y^5+t x^3y^3,\qquad R_t=A(f_t),\qquad
 B_r(t)=R_t\ltimes\C^r,\quad r\geq1.
\]
Every $f_t$ has an isolated critical point at the origin. For every $t$,
\[
 \Der(B_r(t))/\operatorname{rad}\Der(B_r(t))\cong\slie_r(\C).
\]
The algebra $B_r(t)$ admits a connected positive grading if and only if $t=0$. At $t=0$, it admits a positive grading without negative derivations. For $t\ne0$, every derivation of $R_t$ maps its maximal ideal into its square, and $\Der(R_t)$ is nilpotent.
\end{proposition}
\begin{proof}
At a nonzero critical point, put $\rho=\max(|x|,|y|)$. The derivative equation for a coordinate of modulus $\rho$ gives $5\rho^4\leq3|t|\rho^5$. This is impossible for sufficiently small positive $\rho$, proving isolation.

For $t=0$,
\[
 R_0=\C[x,y]/(x^4,y^4).
\]
Give $x,y$ degree one. Every derivation preserves the maximal ideal, so there are no negative derivations. The cotangent space has degree one and the socle is spanned by $x^3y^3$ of degree six. Main Theorem~\ref{thm:main-socle} allows the added space $\C^r$ to have any single integer degree $1\leq c\leq6$.

Assume $t\ne0$, and put $c=3t/5$. The identity
\[
 f_t-\frac{x f_{t,x}+y f_{t,y}}5=-\frac t5x^3y^3
\]
gives the presentation
\[
 R_t=\C\{x,y\}/(x^4+cx^2y^3,\ y^4+cx^3y^2,\ x^3y^3).
\]
Write $\mathfrak r$ for its maximal ideal. The relations imply
\[
 x^5=y^5=x^4y=xy^4=0,\qquad \mathfrak r^6=0.
\]
For example, $x^4y=-cx^2y^4=c^2x^5y^2=0$; the other mixed relation follows by symmetry. Every monomial of degree six is divisible by one of these monomials or by $x^3y^3$.

The classes $u=x^2y^3$ and $v=x^3y^2$ are linearly independent. Indeed, a relation between them expressed in the three defining generators has zero degree-four part. Thus the coefficients of the first two generators have zero constant terms. The degree-five part can only come from linear multiples of $x^4$ and $y^4$, and contains neither $u$ nor $v$.

Let $D\in\Der(R_t)$. Since $D$ preserves $\mathfrak r$, write
\[
 D(x)=ax+by+q_2+q_{\geq3},\qquad
 D(y)=kx+dy+p_2+p_{\geq3},
\]
where the subscripts denote ordinary degree in chosen representatives. Applying $D$ to the first two relations and comparing degree four modulo $\mathfrak r^5$ gives $b=k=0$: the only degree-four initial relations are $x^4$ and $y^4$. Using $\mathfrak r^6=0$, the remaining equations are
\[
 \begin{split}
 c(-2a+3d)u+4[q_2]_{y^2}v&=0,\\
 c(3a-2d)v+4[p_2]_{x^2}u&=0.
 \end{split}
\]
Here $[q_2]_{y^2}$ and $[p_2]_{x^2}$ denote the indicated coefficients. Independence of $u,v$ and $c\ne0$ imply $-2a+3d=3a-2d=0$, hence $a=d=0$. Thus $D(\mathfrak r)\subseteq\mathfrak r^2$ for every $D$. An iterated bracket of $j$ such derivations sends $\mathfrak r$ into $\mathfrak r^{j+1}$. Since $\mathfrak r^6=0$, the fifth term of the lower central series is zero.

A positive grading would have an Euler derivation with positive eigenvalues on $\mathfrak r/\mathfrak r^2$, which is impossible. A positive grading on $B_r(t)$ would induce one on $R_t$ by Lemma~\ref{lem:socle-splitting}, so it too is impossible. The semisimple quotient for all $t$ follows from Theorem~\ref{thm:Tjurina-extensions}(ii).
\end{proof}

All nonzero parameters in this family are contact equivalent, since
\[
 \lambda^{-5}f_t(\lambda x,\lambda y)=f_{t\lambda}(x,y)
 \qquad(\lambda\ne0).
\]
The family therefore exhibits a change between two analytic types. Its positive-grading locus is exactly $\{0\}$, while its semisimple quotient is independent of the parameter.

\section*{AI disclosure}
The authors used ChatGPT, including through
the AI Mathematician (AIM) framework~\cite{AIM}, to assist with language editing,
mathematical exposition, and technical details of the proofs.
The authors reviewed and verified the AI-assisted material and take
full responsibility for the mathematical content of the manuscript.

\end{document}